\documentclass[11pt,a4paper,reqno]{amsart}
\usepackage[margin=30mm,top=29mm,bottom=28mm,headheight=14pt,headsep=13pt]{geometry}
\usepackage[T1]{fontenc}
\usepackage{lmodern}
\usepackage{amssymb,mathtools,enumitem}
\usepackage[protrusion=true,expansion=false]{microtype}
\usepackage{xcolor}
\definecolor{ink}{HTML}{174965}
\usepackage[unicode,breaklinks=true,colorlinks=true,linkcolor=ink,citecolor=ink,urlcolor=ink]{hyperref}
\hypersetup{pdftitle={Independence of pseudo-aleph-one-compactness for R-factorizable topological groups},
 pdfauthor={},pdfsubject={Topological groups and set-theoretic topology},
 pdfkeywords={R-factorizable group, pseudo-aleph-one-compact, finite-support iteration, Martin's axiom, Boolean group}}
\setlist{itemsep=1.5pt,topsep=3pt,parsep=0pt,leftmargin=2.3em}
\allowdisplaybreaks[1]
\newtheorem{thm}{Theorem}[section]
\newtheorem{lem}[thm]{Lemma}
\newtheorem{prop}[thm]{Proposition}
\newtheorem{cor}[thm]{Corollary}
\theoremstyle{definition}
\newtheorem{defn}[thm]{Definition}
\newtheorem{rem}[thm]{Remark}
\newcommand{\R}{\mathbb R}
\newcommand{\F}{\mathbb F_2}
\newcommand{\PP}{\mathbb P}
\newcommand{\QQ}{\mathbb Q}
\newcommand{\B}{\mathbb B}
\newcommand{\MA}{\mathrm{MA}}
\newcommand{\frc}{\mathfrak c}
\newcommand{\supp}{\operatorname{supp}}

\newcommand{\cf}{\operatorname{cf}}

\newcommand{\res}{\mathbin{\upharpoonright}}
\newcommand{\spn}{\operatorname{span}}
\newcommand{\pc}{\text{pseudo-}\aleph_1\text{-compact}}
\newcommand{\one}{\mathbf{1}}
\newcommand{\propQ}{\mathsf{Q}}

\newcommand{\doi}[1]{\href{https://doi.org/#1}{\nolinkurl{doi:#1}}}
\newcommand{\step}[1]{\par\medskip\noindent\textit{#1.}\enspace}
\newcommand{\partstep}[1]{\par\bigskip\noindent\textbf{#1.}\par\nobreak\smallskip\noindent}
\title[Factorization and pseudo-\(\aleph_1\)-compactness]{%
  Independence of pseudo-\(\aleph_1\)-compactness\\
  for \(\mathbb R\)-factorizable topological groups}
\author{Lihong Xie, Jiang Yang, Heng Zhang}
\date{}
\subjclass[2020]{Primary 22A05, 54H11, 03E35. Secondary 03E50, 54D20, 54C30}
\keywords{\(\mathbb R\)-factorizable group, pseudo-\(\aleph_1\)-compactness,
  Boolean group, Martin's axiom, finite-support iteration}
\begin{document}
\begin{abstract}
Assuming the consistency of ZFC, we prove the independence of
Tkachenko's assertion that every \(\R\)-factorizable topological group
is pseudo-\(\aleph_1\)-compact. Both truth values occur with
\(2^{\aleph_0}=2^{\aleph_1}=\aleph_2\).
A fragment of Martin's axiom for \(\sigma\)-linked orders gives the
positive answer by coloring a matrix of group products. A separate
argument gives the positive answer whenever \(2^{\aleph_0}<2^{\aleph_1}\).
For the negative answer we construct a Boolean group of size \(\aleph_1\)
with an uncountable clopen partition. An iteration adds countably many
discrete coordinates for each continuous real function. A finite
amalgamation using truncated auxiliary conditions proves that the
iteration has precaliber \(\aleph_1\). The counterexample also yields
a failure of factorization in a product with a countable Boolean group.
\end{abstract}
\maketitle

\section{Introduction}

Let \(G\) be a Hausdorff topological group. Suppose that each
continuous real function on \(G\) can be recovered continuously from
a homomorphic image of \(G\) with a countable base. The homomorphism
may change with the function. Does this individual factorization
property impose a countability restriction on families of open sets?
We consider the following assertion, denoted by \(\propQ\).

\begin{quote}
Every \(\R\)-factorizable topological group is pseudo-\(\aleph_1\)-compact.
\end{quote}

Here pseudo-\(\aleph_1\)-compactness means that every locally finite
family of nonempty open sets is countable. Tkachenko asked this question in 1991
\cite[Problem~3.6(a), p.~212]{TkSub}. He returned to it in 1998
\cite[Problem~5.4]{TkIntro}, 2002 \cite[Problem~4.3(A)]{TkBetween}
and 2006 \cite[Problem~4.2]{TkImages}. It also appears in the 2008
monograph of Arhangel'skii and Tkachenko
\cite[Open Problem~8.5.1, p.~550]{AT}. In their 2026 paper Reznichenko and Sipacheva
\cite[Question~1]{RS} restated the problem and called a counterexample
a \emph{weird} \(\R\)-factorizable group. We prove that the existence of such a
group is independent of ZFC.

\begin{thm}\label{main}
Assume that ZFC is consistent. Each of the following is consistent
with ZFC and \(2^{\aleph_0}=2^{\aleph_1}=\aleph_2\).
\begin{enumerate}[label=\textup{(\roman*)}]
\item Every \(\R\)-factorizable group is \(\pc\).
\item There exists an \(\R\)-factorizable Boolean group \(G\) with
\[
 |G|=\aleph_1,\qquad \chi(G)=w(G)=\aleph_2
\]
which has an uncountable clopen partition. The group is submetrizable
and has a neighborhood base at zero consisting of open subgroups.
\end{enumerate}
\end{thm}

We also give two sufficient conditions for the positive assertion.
The first, \(2^{\aleph_0}<2^{\aleph_1}\), includes CH. The second is
a fragment of Martin's axiom for \(\sigma\)-linked orders. In particular,
the strict inequality is sufficient but is not necessary in the
relative consistency sense of Theorem~\ref{main}.

\subsection{From compact groups to the locally finite family problem}
The compact case goes back to Pontryagin. His construction of
second-countable quotients \cite[Ch.~III, \S20, Example~37]{Pon}
can be applied to a continuous \(f:G\to\R\) on a compact group by
identifying \(a,b\) when \(f(xay)=f(xby)\) for all \(x,y\in G\).
The maximum of \(\lvert f(xay)-f(xby)\rvert\) over \(x,y\) induces a
metric on the quotient, and \(f\) descends to it. See
\cite[Theorem~8.1.1 and \S8.9]{AT} for the real-function formulation.
In 1966 Comfort and Ross \cite[Theorems~1.1 and~1.2]{CR} showed that a
pseudocompact group is totally bounded and that its continuous real
functions extend to its compact completion. Applying the compact
result there and restricting to the original group gives the same
factorization. In 1988 Tkachenko proved the result for all totally
bounded groups \cite[Theorem~3.8]{TkCompact}. In 1991 he introduced
\(\R\)-factorizability as a property of general topological groups
\cite{TkFactor}. His results include all Lindel\"of groups.

In the paper posing the problem, Tkachenko proved \(\propQ\) for
locally connected groups \cite[Theorem~3.8]{TkSub}. Hern\'andez and
Tkachenko \cite[Theorem~2.3]{HTSub} proved that locally compact
\(\R\)-factorizable groups are \(\sigma\)-compact, which gives another
positive case. A separate question in \cite[Problem~3.6(b)]{TkSub}
asked for the stronger weak Lindel\"of property, meaning that every
open cover has a countable subfamily with dense union. The example
in \cite[Example~8.6.16]{AT} fails that property but is an
\(\R\)-factorizable \(P\)-group. It therefore satisfies
pseudo-\(\aleph_1\)-compactness by Tkachenko's \(P\)-group theorem
\cite{TkP}. This explains why the two questions require different
arguments.

A further positive case comes from the work of Leiderman and
Tkachenko \cite[Theorem~2.1]{LT}. Continuous homomorphic images of
almost connected pro-Lie groups are \(\R\)-factorizable and have
countable cellularity. Countable cellularity implies
pseudo-\(\aleph_1\)-compactness by the thinning argument at the start
of Lemma~\ref{matrix}. The reverse problem has quite different
behavior. Tkachenko \cite[Theorem~2.3]{TkCell} constructed a group of
countable cellularity which fails \(\R\)-factorizability even though
all its countable subsets are closed and \(C\)-embedded.

\subsection{Metric targets, products and weight}
Tkachenko \cite[Theorem~5.21]{TkIntro} showed that
pseudo-\(\aleph_1\)-compactness is precisely what must be added to
\(\R\)-factorizability to allow arbitrary metrizable targets. The same
condition governs products with compact groups
\cite[Theorem~4.26]{TkBetween}. This led to several tests involving
special factors. For example, Hern\'andez and Tkachenko
\cite[Corollary~3.11]{HTP} proved that arbitrary products of
\(\R\)-factorizable \(P\)-groups are \(\R\)-factorizable. They also
proved that a pseudo-\(\aleph_1\)-compact \(P\)-group retains
pseudo-\(\aleph_1\)-compactness on multiplication by a regular
pseudo-\(\aleph_1\)-compact \(P\)-space \cite[Theorem~2.8]{HTL}.
If \(P\) is a nondiscrete \(P\)-group and \(G\) is \(\R\)-factorizable,
then \(P\times G\) is \(\R\)-factorizable exactly when it is
pseudo-\(\aleph_1\)-compact \cite[Theorem~3.9]{TkProd}.

The unrestricted product question took a different turn. He, Peng,
Tkachenko and Zhang \cite{HPTZ} proved that a locally compact
separable metrizable factor preserves \(\R\)-factorizability.
Reznichenko \cite{RezProd} constructed pairs of Lindel\"of groups with
non-\(\R\)-factorizable product. Sipacheva \cite{Sip} obtained
zero-dimensional Boolean examples with one factor second-countable
and all finite powers of the other Lindel\"of. These products fail
the factorization hypothesis of \(\propQ\). A counterexample to
\(\propQ\) must retain that hypothesis while admitting an uncountable
locally finite family.

A useful earlier estimate is \(|C(G,\R)|\le w(G)^{\aleph_0}\) for
an \(\R\)-factorizable group of infinite weight
\cite[Lemma~5.25]{TkIntro}. An uncountable locally finite family gives
at least \(2^{\aleph_1}\) continuous real functions by taking subsums
of suitable functions with disjoint cozero sets. Thus
\(w(G)^{\aleph_0}<2^{\aleph_1}\) implies the desired conclusion.
Reznichenko and Sipacheva \cite[Theorems~A and~4.4]{RS} showed that
any counterexample must be submetrizable and have weight greater
than \(\aleph_1\). More generally, an \(\R\)-factorizable group of
regular uncountable weight \(\kappa\) is pseudo-\(\kappa\)-compact.
At weight \(\aleph_2\) this permits a locally finite family of size
\(\aleph_1\), exactly the size realized in Theorem~\ref{main}.

Lipin, Reznichenko and Sipacheva \cite[Corollary~5.1]{LRS} studied
factorization of maps into \(\R^{\omega_1}\) through a single
second-countable group for all the coordinates of a map. Under CH every
group with this property is second-countable, whereas the existence of
a nonmetrizable example is consistent with ZFC. In the present problem each real
function may use a different homomorphism. Section~\ref{applications}
also treats their question about products with countable groups.

\subsection{Proof strategy}
Section~\ref{prelim} fixes the conventions and collects the results
used below. Section~\ref{positive} proves the two positive implications.
The argument with Martin's axiom uses the values of all subsums on
one matrix of products \(x_it_j\). The argument with the strict
cardinal inequality removes the weight bound by constructing a
strictly decreasing \(\omega_1\)-sequence of closed subgroups inside
a single Polish group.

Section~\ref{base} constructs a clopen partition and introduces a
forcing that factors one continuous function at a time. The central
issue is that joining two finite linear maps can identify a new vector
with a point whose function value is already constrained. In
Theorem~\ref{ccc} we handle such vectors by taking suitable initial
segments of additional conditions. Section~\ref{models} schedules the
functions and reflects continuity in the final topology to a bounded
stage. Section~\ref{applications} gives the consequences for metric
targets, continuous images and products.

\section{Preliminaries}\label{prelim}

\subsection{Groups and factorization}
All topological groups are Hausdorff, and hence Tychonoff
\cite[Theorem~3.3.11]{AT}. Write \(e\) for the identity, or \(0\)
in additive notation. The weight \(w(G)\) is the least size of a
base, and the character \(\chi(G)\) is the least size of a local base
at the identity. A group is \emph{submetrizable} if its topology admits
a coarser metrizable topology. A group is \emph{precompact} or
\emph{totally bounded} if it embeds as a dense subgroup of a compact
group. A \emph{Boolean group} is an abelian
group of exponent at most two, viewed as a vector space over
\(\F=\mathbb Z/2\mathbb Z\). A \emph{\(P\)-group} is a group whose
underlying space is a \emph{\(P\)-space}, meaning that countable
intersections of open sets are open. A base of open subgroups alone
does not ensure this property.

A space is \emph{pseudocompact} if each continuous real function on it
is bounded. It has \emph{countable cellularity} if every pairwise
disjoint family of nonempty open sets is countable. A subspace is
\emph{\(C\)-embedded} if each of its continuous real functions extends
continuously to the ambient space.

A family of subsets of a space is \emph{locally finite} if each
point has a neighborhood meeting only finitely many of its members.
For an infinite cardinal \(\lambda\), a space is
\emph{pseudo-\(\lambda\)-compact} if every locally finite family of
nonempty open sets has cardinality less than \(\lambda\). This
convention agrees with \cite[Definition~1.1]{RS}. A \emph{cozero set}
is the set where a continuous real function is nonzero.
A locally finite family of cozero sets permits arbitrary subsums of
the corresponding functions, since near each point only finitely many
summands can be nonzero.

\begin{defn}\label{rfdef}
A \emph{factor} of \(G\) will mean a continuous surjective homomorphism
\(q:G\to H\) to a second-countable group. A map \(f:G\to X\)
\emph{factors through} \(q\) if there is a continuous \(h:H\to X\)
with \(f=h\circ q\). We call \(G\) \emph{\(\R\)-factorizable} (RF)
if every continuous \(f:G\to\R\) admits such a factorization. It is
\emph{\(m\)-factorizable} if this holds for all continuous maps to
metrizable spaces.
\end{defn}

Surjectivity causes no loss because one may restrict a decoder to
the image, with its subspace topology. We do not require \(q\) to be
open. Tkachenko \cite[Theorem~4.17]{TkEquiv} proved that the class
of RF topological groups is unchanged even if the second-countable
targets are allowed to be semitopological groups, in which
multiplication need only be separately continuous.

Given countably many
factors \(q_n\), their diagonal with its actual image is again a
factor. Indeed, the product has a countable base
\cite[Corollary~2.3.14]{Engelking}, and the coordinate projections give
the required continuous homomorphisms from the image. In particular,
on an RF group every continuous map to a second-countable metrizable
space factors. Embed that space in the Hilbert cube and take the
diagonal of the factors for its coordinates, as in
\cite[Lemma~8.1.2]{AT}.

For a family of homomorphisms into discrete groups, the \emph{initial
topology} is generated by their inverse images of open sets. A base at
\(x\) consists of the sets
\[
 [x;L]=\{z:(\forall a\in L)\ a(z)=a(x)\},
\]
where \(L\) ranges over finite lists of the homomorphisms. At the
identity these are intersections of kernels. If the maps separate
points, their diagonal embeds the group in their product. A group is
\emph{\(\omega\)-narrow} if each identity neighborhood has countably
many left translates covering the group. By Guran's theorem
\cite{Guran}, these are exactly the groups embeddable in products of
second-countable groups. An RF group has such an embedding. To see
this, factor a real function taking value one at \(e\) and vanishing
off a given identity neighborhood, and use one resulting factor for
each neighborhood. This proves \(\omega\)-narrowness
\cite[Proposition~5.3]{TkIntro}. In particular all open subgroups
have countable index. Even completeness together with
\(\omega\)-narrowness does not suffice for RF
\cite[Theorem~2.4]{TkComplete}. The distinction is relevant to the
separate roles of the base forcing and the subsequent refinements.

\subsection{Previously known criteria}
We record the exact forms of the group-theoretic results used in
Section~\ref{applications}.

\begin{enumerate}[label=\textup{(\alph*)}]
\item \emph{Metric targets.} \(G\) is \(m\)-factorizable exactly when it is
both RF and pseudo-\(\aleph_1\)-compact \cite[Theorem~5.21]{TkIntro}.
Equivalently, every continuous pseudometric \(d\) on \(G\) has
the form \(d(x,y)=\rho(q(x),q(y))\) for a factor \(q:G\to H\)
and a continuous pseudometric \(\rho\) on \(H\)
\cite[Proposition~8.5.1 and Theorem~8.5.2, p.~539]{AT}.
\item \emph{Compact factors.} If \(G\) is \(m\)-factorizable, then
\(G\times K\) is \(m\)-factorizable for every compact group \(K\).
Conversely, if \(G\times\F^{\omega_1}\) is RF, then \(G\) is
\(m\)-factorizable \cite[Theorem~8.5.5]{AT}. Here \(\F\) is discrete.
\item \emph{\(P\)-groups and images.} A \(P\)-group is RF exactly
when it is \(\pc\) \cite{TkP}. See also \cite[Theorem~1.1]{HTP}
and \cite[Theorem~8.6.12]{AT}. A continuous homomorphic image of an
RF group is RF if the image is a \(P\)-group
\cite[Theorem~3.1]{TkImages}. Every open continuous surjective
homomorphism from an RF group has an RF range
\cite[Theorem~3.10]{TkSub}.
\end{enumerate}

We will also need the distinction between factorization on a product
group and on a product of spaces. In the following definition all
spaces, including the two target spaces, are Tychonoff.
A product \(X\times Y\)
is \emph{multiplicatively \(\R\)-factorizable} if every continuous
real function on it factors continuously through \(p\times q\)
for continuous maps of the two spaces onto second-countable spaces.
Reznichenko \cite{RezProd} proved the implication from group
factorization to this property. Reznichenko and Sipacheva
\cite[Theorems~3.1 and~3.2]{RS} proved that \(G\times H\) is RF
as a group exactly when both groups are RF and the product has
this space property. For \(G=H\) the space property alone suffices.
The square result uses a factorization theorem for topological
algebras \cite{RezAlg}. The proof of Lemma~\ref{matrix} only needs
functions of the form \((x,y)\mapsto f(xy)\), for which the single
group hypothesis on \(G\) gives the required rectangles directly.

\subsection{Completions and Polish spaces}
A Polish space is a separable completely metrizable space. The
Ra\u{\i}kov completion of a group is its completion for the two-sided
uniformity. A continuous homomorphism from a dense subgroup to a
Ra\u{\i}kov-complete group extends uniquely to the ambient group
\cite[Theorem~3.6.10 and Proposition~3.6.12]{AT}. In particular,
continuous homomorphisms extend to the respective completions.
For a second-countable group the completion is Polish. A compatible
bounded left-invariant metric exists by \cite[Corollary~3.3.13]{AT}.
Its sum with its pullback by inversion induces the two-sided
uniformity, and metric completion preserves separability.
Closed subspaces, open subspaces and countable products of Polish
spaces are Polish \cite[Proposition~3.3 and Theorem~3.11]{Kechris}.
An analytic subset of a Polish space is a continuous image of a
Polish space, with the empty set allowed
\cite[Definition~14.1]{Kechris}. We use only the cardinal bound on the
number of these sets, proved in Section~\ref{ch}.

\subsection{Set theory and forcing}
We write \(\omega\) and \(\omega_1\) for the first infinite and first
uncountable ordinals, \(\frc=2^{\aleph_0}\) for the continuum and
\(\cf(\alpha)\) for cofinality. CH states that \(\frc=\aleph_1\).
GCH states that \(2^\lambda=\lambda^+\) for every infinite cardinal
\(\lambda\). We will use two countability facts.
\begin{enumerate}[label=\textup{(\roman*)}]
\item The Hewitt--Marczewski--Pondiczery theorem
\cite[Theorem~11.2]{Hodel} implies that the product
\(\omega^{\omega_1}\) of discrete spaces is separable, since
\(\aleph_1\le\frc\). Equivalently, a countable family of functions
\(\omega_1\to\omega\) realizes every finite prescription.
\item The \(\Delta\)-system lemma \cite[Theorem~9.18]{Jech} gives
an uncountable subfamily of any uncountable family of finite sets
whose pairwise intersections are all the same set, called the root.
For indexed families, repetitions can be retained if a single set
occurs uncountably often. Otherwise choose distinct representatives.
\end{enumerate}

In a forcing order a smaller condition is stronger. Two conditions
are compatible if they have a common extension. An antichain is a set
of pairwise incompatible conditions. A poset satisfies the
\emph{countable chain condition} (ccc) when every antichain is countable.
A set is \emph{linked} if each pair is compatible and \emph{centered}
if every finite subset has a common extension. A poset is
\emph{\(\sigma\)-linked} if it is a countable union of linked sets.
It has \emph{precaliber \(\aleph_1\)} if every uncountable subset
has an uncountable centered subset, cf.\ \cite[\S3]{Weiss}.
Each of these two properties implies ccc.

A set \(D\) is dense if every condition has an extension in \(D\).
We use the following restricted form of Martin's axiom, with the size
bound on the order included throughout
\cite[\S1.2]{MS}, \cite[Definition~5.3]{Weiss}.
\begin{quote}
\(\MA_{\omega_1}(\sigma\text{-linked})\) for small orders asserts
that for each nonempty \(\sigma\)-linked poset of size at most \(\aleph_1\)
and each family of at most \(\aleph_1\) dense sets, there is a
family directed toward stronger conditions meeting them all.
\end{quote}
Taking the upward closure gives a filter. The full Martin's axiom
for ccc orders and fewer than \(\frc\) dense sets implies this
fragment when \(\frc>\aleph_1\).

We use set forcing in the sense of Cohen \cite{Cohen}. For the forcing
theorem, the maximum principle and the relative consistency argument
we use \cite[Theorems~14.5--14.7 and pp.~218--219]{Jech}.
A name is denoted by a dot and the canonical name for a ground-model
object by a check. A generic filter meets every ground-model dense set.
A complete suborder preserves incompatibility and maximal antichains,
so restricting a generic filter gives a generic filter for that
suborder. A finite-support iteration takes the direct union of its
initial segments at limits, identifying conditions with their
extensions by trivial coordinates. We use the following standard
facts.
\begin{enumerate}[label=\textup{(\alph*)}]
\item A ccc forcing preserves cardinals and cofinalities
\cite[Theorem~14.34]{Jech}. A name for a subset of a fixed set may
be coded by antichains deciding membership, one per element
\cite[Ch.~VII, \S5]{Kunen}.
\item A finite-support iteration of forcings each forced ccc by its
prefix is ccc \cite[Theorem~16.9]{Jech}. For a limit length \(\alpha\)
and a ground-model set \(S\) with \(|S|<\cf(\alpha)\) in the final
extension, every subset of \(S\) in that extension appears in an
earlier extension \cite[Ch.~VIII, Lemma~5.14]{Kunen}. In
Proposition~\ref{negative} we bound the supports of specific names
and give a separate argument for the reflection of continuity.
\end{enumerate}
We use the iteration theorem only for the positive model.
For the negative model we specify the finite tables and prove the
chain condition directly for their combined order.

\section{Two sufficient conditions for \texorpdfstring{pseudo-\(\aleph_1\)-compactness}{pseudo-aleph-one-compactness}}\label{positive}

\subsection{A matrix of group products}
Reznichenko and Sipacheva used functions pulled back under
multiplication to study free topological groups over the Sorgenfrey
line \cite[Theorem~7 and Corollary~10]{RSFree}. Their criterion
for products of spaces \cite[Proposition~2.1]{RS} involves countable
unions of cozero rectangles. We will use a related observation.
If \(f=hq\) witnesses RF, then for any real \(a\) the relation
\(f(xy)>a\) is the inverse image under \(q\times q\) of an open set
in the square of a second-countable group. It is therefore a countable
union of rectangles. The point of the next lemma is that a single
uncountable square works for all the subsums, although their factors
may vary. A rectangle in \(I^2\) means a set \(A\times B\) with
\(A,B\subseteq I\).

\begin{lem}\label{matrix}
If \(\propQ\) fails, there are an uncountable \(I\subseteq\omega_1\) and a
map \(c:I^2\to\omega_1\) satisfying the following conditions.
\begin{enumerate}[label=\textup{(M\arabic*)}]
\item \(c(i,i)=i\).
\item \(c(i,j)\ne j\) for \(i\ne j\), and \(c(i,j)\ne i\) for \(i>j\).
\item \(c(l,j)=l=c(i,j)\) implies \(i=l\).
\item For every \(B\subseteq\omega_1\), \(c^{-1}(B)\) is a countable
union of rectangles in \(I^2\).
\end{enumerate}
\end{lem}
\begin{proof}
Take a counterexample \(G\). Choose \(\aleph_1\) members of a witnessing
family and shrink each to a nonempty open set meeting only finitely many
of the original sets. The intersection graph has finite degrees, hence
countable connected components. Taking one vertex per component gives
disjoint nonempty locally finite open sets \(U_i\), \(i<\omega_1\).

By \(\omega\)-narrowness every open subgroup of \(G\) has countable
index. If \(G\) had a nonempty
separable open subset, its translate containing the identity would generate
a separable open subgroup by finite products and countable union. The
countable index would make \(G\) separable, contrary to the disjoint open
sets. Thus the closure of any countable set has empty interior, since an
open subspace of a separable space is separable.

Choose \(d_i\in U_i\) and symmetric open identity neighborhoods \(W_i\)
with \(d_iW_i^2\subseteq U_i\). Recursively take
\[
 t_i\in W_i\setminus\overline{\{t_j:j<i\}},\qquad
 x_i=d_it_i^{-1}\in U_i.
\]
There are open neighborhoods \(V_i\) of \(d_i\) such that
\begin{equation}\label{shrink}
 V_i\subseteq d_iW_i,\qquad V_iV_i^{-1}x_i\subseteq U_i,\qquad
 V_i\cap x_i\{t_j:j<i\}=\varnothing .
\end{equation}
The middle condition uses continuity at \((d_i,d_i)\), and the last uses
the recursion. Take continuous \(u_i:G\to[0,1]\) equal to \(1\) at \(d_i\)
and zero outside \(V_i\). For any \(B\subseteq\omega_1\), local finiteness
gives a continuous \(F_B=\sum_{i\in B}u_i\).

Write \(F_{\omega_1}=h q\). The open set
\(\{(a,b)\in q(G)^2:h(ab)>1/2\}\) is a countable union of open rectangles.
It contains all \((q(x_i),q(t_i))\). One rectangle contains uncountably
many of these indexed pairs, with index set \(I\). Thus every entry
\(x_it_j\), \(i,j\in I\), has a unique label \(l=c(i,j)\) for which
\(u_l(x_it_j)>1/2\). The label may be outside \(I\). For each \(B\), the
relation \(c(i,j)\in B\) on this same square is exactly
\(F_B(x_it_j)>1/2\). Factoring \(F_B\) and pulling back the open rectangles
proves (M4).

The diagonal gives (M1). If \(x_it_j\in V_j\), then
\(x_i\in d_jW_j^2\subseteq U_j\), so \(i=j\). For \(i>j\), the last
condition in \eqref{shrink} excludes \(V_i\). This proves (M2). Finally,
if \(x_lt_j,x_it_j\in V_l\), then
\[
 x_i=(x_it_j)(x_lt_j)^{-1}x_l\in V_lV_l^{-1}x_l\subseteq U_l,
\]
giving (M3). The multiplication order here allows noncommutative groups.
\end{proof}

\subsection{A \texorpdfstring{\(\sigma\)}{sigma}-linked coloring order}

\begin{prop}\label{ma}
The restricted form of \(\MA_{\omega_1}(\sigma\text{-linked})\)
in Section~\ref{prelim} implies \(\propQ\).
\end{prop}
\begin{proof}
Given the matrix, call \(A\subseteq I\) admissible if
\[
 i,j\in A,\quad c(i,j)\in A\quad\Longrightarrow\quad c(i,j)=i .
\]
Let \(P\) consist of finite partial colorings \(p:I\rightharpoonup\omega\)
with admissible color classes. Extension is stronger. Including any
specified point is dense, by using a fresh color.

Fix a countable family of functions \(h:\omega_1\to\omega\) realizing
all finite prescriptions, as in Section~\ref{prelim}. For an explicit
choice, assign distinct binary real codes to the
ordinals, then use all finite initial segment lengths and all maps of
the corresponding finite code spaces to \(\omega\). For each such \(h\) and
each \(k\) fix a countable decomposition of
\(\{(i,j):h(c(i,j))=k\}\) into rectangles by (M4).

For a condition with ordered domain \(a_0<\cdots<a_{m-1}\), choose \(h\)
taking \(a_r\) to \(r\) and every output \(c(a_r,a_s)\) outside the
domain to \(m\). Record \(m\), the vector of colors, \(h\), and, for each
ordered pair \(r,s\) of equal color (including \(r=s\)), the number
\(k=h(c(a_r,a_s))\) and the index of a rectangle in that decomposition
containing \((a_r,a_s)\). There are countably many records.

Suppose two conditions have the same record, with domains listed as
\(a_r\) and \(b_r\). Any common point has the same position by \(h\),
so the union is a function. Within either domain an output originally
outside that domain has \(h\)-value \(m\), so it cannot enter the other
domain. An output already inside keeps its color. Thus within-domain
pairs remain admissible. For a cross pair of equal color \(a_r,b_s\),
the recorded rectangle gives
\[
 h(c(a_r,b_s))=h(c(b_r,b_s))=k.
\]
If the cross output belongs to the combined class of that color, \(k\)
is a position of that color. In the second condition the within-domain
output must be \(b_k\), since all external outputs received \(m\).
Admissibility forces \(k=r\) and \(c(b_r,b_s)=b_r\). The cross output
is either \(a_r\) or \(b_r\). In the latter case (M3) forces \(a_r=b_r\).
Reversing the two conditions handles the other cross pairs. Their union
is a condition, proving that \(P\) is \(\sigma\)-linked.

The axiom gives a directed family covering \(I\). Its union is a countable
coloring with admissible classes, since every finite violation would
already occur in one condition. Let \(A\) be an uncountable class. By
(M1) and (M4), one rectangle contained in \(c^{-1}(A)\) contains
\((i,i),(j,j)\) with \(i>j\) in \(A\). Thus \(c(i,j)\in A\), contrary
to admissibility and (M2).
\end{proof}

\subsection{The strict cardinal inequality}\label{ch}

The next proof needs no forcing axiom. We first encode an arbitrary
family of factors by one continuous real function near the points
\(d_i\). We then use a recursion in which each new factor must
strictly reduce a closed subgroup of one fixed Polish group.

\begin{prop}\label{strict}
If \(\frc<2^{\aleph_1}\), then \(\propQ\) holds.
\end{prop}
\begin{proof}
Suppose \(G\) is RF with \(U_i,d_i\) as in Lemma~\ref{matrix}.
Write \(s\preceq r\) when a continuous homomorphism decodes \(s\) from
\(r\). Write \(\bigvee\) for the diagonal with its actual image.
Let \(P_r\) be the Ra\u{\i}kov completion of \(r(G)\), which is Polish
by Section~\ref{prelim}. We use the extension property stated there.

First fix, for each \(i\), a continuous \(v_i:G\to[0,1]\) vanishing
outside \(U_i\) and equal to one on \(d_iW_i'\) for some open identity
neighborhood \(W_i'\). For instance, take \(v_i=\min(1,2u_i)\)
and shrink around \(d_i\). Applying RF to an identity bump inside \(W_i'\)
gives a factor \(a_i\) and an open identity neighborhood \(N_i\) of
its image group with \(a_i^{-1}(N_i)\subseteq W_i'\). For any later
choice of factors \(s_i\), take compatible metrics \(\rho_i\le1\) on their
images. A single continuous function
\[
 F(x)=\sum_{i<\omega_1} v_i(x)
 \big[1-\rho_i(s_i(d_i^{-1}x),e)\big]
\]
has a factorization \(F=Hp\) by local finiteness and RF. For
\(a_i(t)\in N_i\) one has
\[
 1-H(p(d_i)p(t))=\rho_i(s_i(t),e).
\]
Thus \(\ker(p\vee a_i)\subseteq\ker s_i\), and the induced homomorphism
on the joint image is continuous at the identity by the same equality.
Consequently \(s_i\preceq p\vee a_i\) simultaneously for all \(i\).

For a fixed Polish space \(P\), there are at most \(\frc\) analytic
subsets of \(P\). Indeed a complete
separable metric space and a continuous map from it into \(P\) are
determined up to isometry of the domain by a countable dense distance
matrix and the corresponding sequence of values. The empty image can
be added separately.

Recursively, before stage \(i\) put
\[
 R_i=\bigvee_{j\le i}a_j\ \vee\ \bigvee_{j<i}s_j .
\]
This is a countable diagonal. Choose \(J_i\subseteq\omega_1\) which
is not the trace \(\{\xi:R_i(d_\xi)\in A\}\) of any continuous
image \(A\subseteq P_{R_i}\) of a Polish space. This uses precisely
the strict inequality. Factor the function
\(\sum_{\xi\in J_i}u_\xi=h_i s_i\) by RF, using the bumps of
Lemma~\ref{matrix}. It has values \(\one_{J_i}(\xi)\) at the centers.

Having chosen every \(s_i\), take the one factor \(p\) constructed above.
Define a closed subgroup \(E_i\) of the product and a closed subgroup
\(K_i\) of its second factor by
\[
 E_i=\overline{(R_i,p)(G)}\subseteq P_{R_i}\times P_p,\qquad
 K_i=\{y\in P_p:(e,y)\in E_i\}.
\]
For \(i<j\) the extended projection from \(P_{R_j}\) to \(P_{R_i}\),
together with the identity on \(P_p\), carries \(E_j\) into \(E_i\).
Thus \(K_j\subseteq K_i\). Since \(s_i\preceq R_i\vee p\), a continuous
homomorphism \(\Phi_i:E_i\to P_{s_i}\) extends the decoder.

Choose open sets in \(P_{s_i}\) with traces \(\{h_i>2/3\}\) and
\(\{h_i<1/3\}\) on \(s_i(G)\). They are disjoint by density. The inverse
images under \(\Phi_i\) are open in the Polish space \(E_i\), hence
Polish. Their projections to \(P_{R_i}\) are therefore analytic.
These projections cannot be disjoint, since otherwise
the first one would have exactly the forbidden trace \(J_i\).
Indeed, the first projection contains \(R_i(d_\xi)\) for
\(\xi\in J_i\), and the second open set projects onto a set
containing \(R_i(d_\xi)\) for every \(\xi\notin J_i\). Taking
the quotient of two points with common first coordinate gives
\((e,y)\in E_i\) with \(\Phi_i(e,y)\ne e\). On the other hand
\(R_{i+1}\) already includes \(s_i\). The two decodings of \(s_i\) on
\(E_{i+1}\) agree by continuity and density, so \(\Phi_i(e,z)=e\) for
all \(z\in K_{i+1}\). This proves \(K_{i+1}\subsetneq K_i\).

A fixed countable base of \(P_p\) must then supply a distinct basic
open set meeting \(K_i\) and missing \(K_{i+1}\) for each \(i<\omega_1\),
an impossibility. No projection of completions was required to be onto.
\end{proof}

\section{A finite-support construction of the group}\label{base}

We first force a partition that will persist under all later refinements
of the topology. Each subsequent step handles a single function. The
group and the range of every discrete coordinate are fixed in advance.

Work in a ground model of ZFC and let
\[
 G=\bigoplus_{i<\omega_1}\F e_i,\qquad
 W=\bigoplus_{m<\omega}\F,\qquad
 V_F=\spn\{e_i:i\in F\}\quad(F\in[\omega_1]^{<\omega}).
\]
We give \(W\) the discrete topology. All vector spaces and linear maps in
the construction are over \(\F\). The sets of vectors here are fixed under
forcing. Parity means the size of the support modulo \(2\). Write
\[
 b(x)=\max(\supp x)+\omega\quad(x\ne0)
\]
using ordinal addition. All ordinals in the definition of the forcing
are ground-model ordinals. We prove ccc for the combined forcing
in Theorem~\ref{ccc}.

\step{Independent extensions}
Given \(H\subseteq X\) finite-dimensional vector spaces and
\(a:H\to W\), extend \(a\) to \(X\) by mapping a basis of a complement
to vectors linearly independent modulo \(a(H)\). Such vectors exist
because \(W\) is infinite-dimensional. For the extension \(\widetilde a\),
\begin{equation}\label{ind}
 \widetilde a(y)=a(x),\quad x\in H\quad\Longrightarrow\quad y\in H .
\end{equation}
All independent extensions below have this precise meaning, separately
for each linear map.

\subsection{The initial forcing \texorpdfstring{\(\B\)}{B}}

A condition consists of a finite \(F\subseteq\omega_1\) and a linear map
\(h_i:V_F\to W\) for each \(i\in F\). Require that the sets
\[
 U_i^F=\{x\in V_F:h_i(x)=h_i(e_i)\}
\]
be pairwise disjoint and satisfy
\begin{equation}\label{ownership}
 x\in U_i^F\quad\Longrightarrow\quad x\text{ is odd and } i<b(x).
\end{equation}
A stronger condition extends the finite set and every old table.
Omitting the bound on \(i\) would allow uncountably many mutually
incompatible choices of the part containing a fixed odd vector.
Indeed, for \(x=e_0+e_1+e_2\) take the three corresponding rows
injective and a fourth row indexed by \(k>2\) with kernel
\(\langle x+e_k\rangle\), on the four-generator space. Without the
bound these conditions would form an uncountable antichain, as
two different fourth rows would put \(x\) in different parts.

\begin{lem}\label{base-dense}
The generic maps \(h_i:G\to W\) are total and separate points. Their
distinguished fibers \(U_i=h_i^{-1}\{h_i(e_i)\}\) partition the odd vectors.
\end{lem}
\begin{proof}
To include a new generator, extend every old map independently and make
the new row injective on the enlarged space. By \eqref{ind} all old
distinguished fibers are unchanged, and the only new member in the
new row's fiber is its own generator. This operation also lets us
separate any specified nonzero vector from zero by a fresh row after
including its support. We can choose that fresh row in
\(\omega\setminus F\). Thus the first countably many rows already
separate all points, giving a coarser metrizable group topology.

For any odd \(x\), include its support first. If \(x\) is still uncovered,
choose \(k\notin F\) with \(\max(\supp x)<k<b(x)\). There are infinitely
many such candidates before removing \(F\). Extend the old maps
independently and give the new \(h_k\) kernel exactly
\(\langle x+e_k\rangle\). Its fiber at \(e_k\) is exactly \(\{x,e_k\}\),
which is eligible and disjoint from all old fibers. These dense
requirements give coverage. Any failure of uniqueness or parity would
already occur in one finite condition by directedness.
\end{proof}

Give \(G\) the initial group topology from these maps. Every kernel
\(\ker h_i\) consists of even vectors because \(e_i+\ker h_i\) consists
of odd vectors. Hence the even subgroup is open. It and all the \(U_i\)
give a clopen partition. At every point the part containing it is a
neighborhood meeting no other part. This persists through all refinements
below. Separation gives a Hausdorff group embedded in a product of discrete
groups, hence a Tychonoff group.

\subsection{The refinement order \texorpdfstring{\(\QQ(f)\)}{Q(f)}}

In an intermediate universe suppose a real function \(f\) is continuous
for the initial topology from the maps already constructed. A condition
in \(\QQ(f)\) consists of finite \(F\subseteq\omega_1\), finite
\(N\subseteq\omega\), linear maps \(q_n:V_F\to W\) for \(n\in N\), and
finitely many triples \((n,x,J)\), called promises. Here \(n\in N\),
\(x\in V_F\), and \(J\) is a bounded open interval with rational endpoints.
Validity of a promise means
\begin{equation}\label{promise}
 (\forall y\in V_F)\quad q_n(y)=q_n(x)\quad\Longrightarrow\quad f(y)\in J .
\end{equation}
Every promise must be valid. An extension enlarges the data, preserving
all old maps on their old domains and retaining all old promises, with
validity required on the entire enlarged domain.

\begin{lem}\label{single}
In the extension by this order there are total linear maps \(q_n:G\to W\)
such that \(f\) is a continuous function of \((q_n)_{n<\omega}\) on the
actual image.
\end{lem}
\begin{proof}
Independent extension includes any generator without creating a new
equality in \eqref{promise} with a promised value. Any missing index can
be added with no promises. Given \(x,J\) with \(f(x)\in J\), include its
support and use a fresh \(n\) with an injective table on \(V_F\). Add
\((n,x,J)\). Thus in the generic object
\begin{equation}\label{global}
 \forall x,J\quad f(x)\in J\quad\Longrightarrow\quad
 \exists n\quad q_n^{-1}\{q_n(x)\}\subseteq f^{-1}(J).
\end{equation}
Indeed, for each \(y\in G\) a common extension contains the promise
and the support of \(y\). With \(q=(q_n)_{n<\omega}\), any two points in
one fiber of \(q\) have the same \(f\)-value, since rational intervals
separate reals. The induced map on \(q(G)\subseteq W^\omega\) is continuous
by the one-coordinate neighborhoods in \eqref{global}. This image is
a second-countable Hausdorff group. In the refined topology all \(q_n\)
are continuous.
\end{proof}

\subsection{The iteration and its projections}\label{preparation}

Fix an ordinal \(\theta\ge1\). The stronger condition is smaller.
We define
the negative-model forcing directly by finite tables. This also fixes
which condition must force a table to be valid.

\step{The recursive order}
Put \(\PP_0=\{\one\}\) and \(\PP_1=\B\). For \(0<\delta<\theta\),
choose a \(\PP_\delta\)-name \(\dot f_\delta\) forced continuous from
\(G\) to \(\R\) for the topology \(\tau_\delta\) generated by all
\(h_i\) and \(q_{\beta,n}\) with \(0<\beta<\delta\). Even at a limit
we generate the topology anew from these maps. We specify the names
in Section~\ref{models}. The chain condition proof works for any
such choice. Let \(\mathcal T\) be the ground-model set of all
syntactically correct finite tables of Section~\ref{base} for the
refinement order, before imposing \eqref{promise}. Define
\begin{equation}\label{pairs}
 \PP_{\delta+1}=\{(p,t)\in\PP_\delta\times\mathcal T:
                  p\Vdash_{\PP_\delta}\check t\in\QQ(\dot f_\delta)\}.
\end{equation}
Order pairs by strengthening the prefix and extending the table as
finite data. The empty table is the largest element at a coordinate.
Identify a condition with its extensions by empty tables. At limits take
the union under these inclusions. A support consists of the coordinates
with nonempty tables. Thus every support is finite and
\(|\PP_\eta|\le\max(\aleph_1,|\eta|)\) for \(\eta\le\theta\).
Here and below the vector sets use the fixed ground-model index set,
regardless of what has yet been proved about preservation.

\step{Projections and stage generics}
If \(u\le p\res\eta\), replace the prefix of \(p\) by \(u\) and keep
all its tables at stages \(\ge\eta\). This gives a condition below
\(p\), by induction through the finitely many remaining entries and
monotonicity of forcing in \eqref{pairs}. A common extension restricts
to a common extension. Moreover, any maximal antichain of the shorter
order stays predense in the longer one. Indeed, strengthen the
restriction below a member of the antichain and perform the replacement.
Hence all prefixes are complete suborders.

Fix a generic filter and first restrict it to \(\PP_{\delta+1}\).
The upward closure of its stage-\(\delta\) tables is directed and
meets every dense set of \(\QQ(f_\delta)\) from the prefix extension.
To see this, take a name \(\dot D\) and a condition \(p_0\)
in the prefix generic forcing that \(\dot D\) is dense.
Below any \((p,t)\) with \(p\le p_0\), strengthen \(p\) to \(p'\)
and choose \(t'\in\mathcal T\) with
\[
 p'\Vdash \check t'\in\dot D,\qquad t'\text{ extends }t.
\]
This is possible since every table is a finite object from the ground
model. Such pairs are dense below \(p_0\) padded by the empty table.
This proves the assertion and justifies applying Lemma~\ref{single}
to each stage. The same projection argument gives the base generic.

In the convention of \cite[Definition~16.1]{Jech} a name for a second
coordinate must be forced valid by \(\one\). A table in \eqref{pairs}
need only be valid below \(p\). If translating to that convention, use
a name equal to \(t\) when \(t\) is valid and to the empty table
otherwise. Conversely, a prefix can be strengthened to decide any
name for a finite table. The direct definition and the preceding
projection proof avoid dependence on this choice of convention.

\subsection{Preparing all the old collisions}
The equality in \eqref{promise} can hold at several vectors. We need
a certificate of continuity at each of them, including those different
from the point named in the promise.

\begin{defn}\label{prepared}
A condition \(p\) is \emph{prepared} if the following hold.
\begin{enumerate}[label=\textup{(\alph*)}]
\item The base and all active positive stages are given by ground-model
finite tables on a common generator set
\(F\). The finite sets \(N\) may vary with the stage.
\item At each active \(\delta>0\), for each promise \((n,x,J)\) and each
\(y\in V_F\) with \(q_{\delta,n}(y)=q_{\delta,n}(x)\) in its table,
there is a recorded finite list \(L\) of earlier coordinates.
Every coordinate in \(L\) is present in the condition \(p\), and
\(p\res\delta\) forces
\begin{equation}\label{witness}
 (\forall z\in G)\quad
 \left[\left(\bigwedge_{a\in L}a(z)=a(y)\right)\Longrightarrow
 \dot f_\delta(z)\in J\right].
\end{equation}
\end{enumerate}
For an empty list the antecedent is true. Each listed coordinate
is a whole map, specified by
a base index \(i\) or an earlier pair \((\beta,m)\). The lists are
certificates for the proof, with no change to the iteration order.
\end{defn}

\begin{lem}\label{density}
Prepared conditions are dense. One can in addition require the presence
of any prescribed finite sets of generators and earlier coordinates.
\end{lem}
\begin{proof}
First, inclusion of such finite data is dense without the preparation
requirement. At the base use Lemma~\ref{base-dense}. At a positive
coordinate use the extension operations of Lemma~\ref{single}, and
keep the tables above it by prefix replacement. These operations
need no decision about a new value of the function since they introduce
no new collision with any promised point. This can be done at all
the finitely many specified stages.

Induct on the length for preparation. We may include the requested
generators at the base at the outset. With just the base there is nothing
more to prove. Otherwise let \(\delta\) be the largest positive active stage.
Its finite table is already specified. By \eqref{promise} the prefix forces \(\dot f_\delta(y)\in J\) for each
collision with a promise. Earlier coordinates are discrete-valued,
so continuity gives \eqref{witness}. Strengthen the prefix finitely
often to decide all the required finite lists and force the displayed
implications. Each list uses a finite tuple from a fixed set of indices,
so it can be decided without deciding any whole map. Prepare this
stronger lower restriction by induction, including the lists' coordinates
and the entire generator set of the top table.

The common lower domain may have grown. Extend the top maps
independently to that domain. No new point has the same value as
a promised point by \eqref{ind}. Thus the lists already chosen suffice,
and the top table stays valid. All operations strengthened the
original condition. At a limit length a finite nonempty support
still has a largest member, so the same induction applies.
\end{proof}

\section{Finite amalgamation and the chain condition}\label{amalgamation}

\begin{thm}\label{ccc}
For every ordinal \(\theta\ge 1\) and every choice of names satisfying
the continuity requirement of Section~\ref{preparation}, the forcing
\(\PP_\theta\) satisfies the countable chain condition.
\end{thm}
\begin{proof}
Start with a family indexed by \(\omega_1\) and strengthen its
members by Lemma~\ref{density}. We keep the indices even if some
of the strengthened conditions coincide. We construct a common
extension of two of them. This proves ccc directly, without assuming
that \(\QQ(f)\) is ccc over an arbitrary initial topology.

\partstep{Step 1. The finite data shared by the conditions}

Apply the finite \(\Delta\)-system lemma to the generator sets, with root
\(F_*\), and put \(R=V_{F_*}\). For clarity, the lemma for \(\aleph_1\)
finite sets follows by thinning to a fixed size and inducting on it.
If some point occurs uncountably often, remove it in that subfamily
and use induction. Otherwise choose disjoint sets recursively, since
only countably many members are excluded by all earlier choices at
any countable stage.

After discarding countably many members, all nonroot generators are
above \(b(r)\) for every nonzero \(r\in R\), by disjointness of the
nonroot sets. Thin to successive blocks of nonroot generators, in
increasing order of type \(\omega_1\). This is possible since every
bounded subset of \(\omega_1\) is countable. If the blocks are empty,
the order requirement is vacuous. Apply the same \(\Delta\)-system
lemma to the finite sets of positive active stages, obtaining a root \(J_*\).

Identify the generator sets in increasing order and the stage sets in
increasing order, preserving root positions in each. Thin to a fixed
finite pattern. This includes the two sizes, root positions, all linear
table entries, all index sets \(N\), all promises (with vectors given by
basis positions), and the positions of all coordinates in the witness
lists. There are only countably many patterns since \(W\) is countable.
Use the word \emph{copy} for a member of this family. Write
\(V=R\oplus T\) for the common finite-dimensional space in abstract
basis positions and \(V_C=R\oplus T_C\) for its realization in a copy
\(C\). The realization of \(v\in V\) is written \(v^C\).
At a common stage the function name is the same. No invariance of
names at different stages is assumed. The stage ordinals are used
only as stage indices. A coincidence between a stage ordinal and a
generator label has no effect, as the two kinds of indices are distinct.

\partstep{Step 2. Adding copies in decreasing order of the common stages}

The purpose of the construction is to certify a function value on a
mixed vector by a value in one original finite table. We may use
additional members of the thinned family for this purpose, keeping
only their earlier stages.

Each selected copy \(C\) has a cutoff \(\lambda_C\in J_*\cup\{\infty\}\).
We keep its base and exactly its positive stages strictly below
\(\lambda_C\). Start with two full copies \(A,B\) of cutoff \(\infty\).
Put \(D_A=V_A\), \(D_B=V_B\). For the selected copies let
\[
 X=R\oplus\bigoplus_C T_C,\qquad
 \pi:X\longrightarrow V
\]
where \(\pi\) fixes \(R\) and identifies each \(T_C\) with \(T\)
linearly. It adds the components in matching positions.
These spaces and maps are enlarged as copies are added. The map
\(\pi\) preserves parity, even when matched coordinates cancel.

Process the finite set \(J_*\) in strictly decreasing order. Immediately
before step \(\gamma\), freeze the current \(X\) for this step.
For each coset \(z+R\) of this space lying outside all current \(D_C\),
select one representative \(z\) and one separate fresh copy \(C\).
For this copy set
\begin{equation}\label{attach}
 \lambda_C=\gamma,\qquad z_C=z,\qquad
 D_C=V_C+\langle z_C\rangle .
\end{equation}
All the new \(z_C\) of this step are taken in the frozen space.
Enlarge \(X\) by the new \(T_C\)'s only after determining this list.
At the next smaller common stage all these new copies are available.

Choose the blocks of nonroot generators in strictly decreasing order
of their ordinals as copies are selected, starting with \(A,B\).
There is a finite bound on the number needed. Starting with \(m=2\),
replace \(m\) by \(m+2^{m\dim T}\) once for each common stage.
The final integer suffices because the number of cosets of \(R\)
in the space before a step is at most \(2^{m\dim T}\).
Thus one can reserve a sufficiently long finite block sequence and
read it backwards. If \(T=0\), no additional copies are required.

\partstep{Step 3. Properties of the enlarged spaces}

In the final space \(X\) we have
\begin{align}
 D_C\cap D_E&=R &&(C\ne E),\label{intersect}\\
 y\in D_C\setminus V_C&\ \Longrightarrow\
 \supp y\text{ contains an index above all generators of }V_C .
 \label{high}
\end{align}
For \eqref{intersect}, pass to the quotient by \(R\). A newly added
summand \(T_C\) is independent of the old space and of the other
new summands. Hence an intersection with an older space can only
come from the line of \(z_C+R\), which was chosen outside it. For
two copies added at the same step the two nonzero lines are distinct,
since distinct nonzero vectors over \(\F\) span distinct lines.
This proves the assertion by induction. The lines need only be
pairwise distinct. No linear independence of the whole list of
representatives is being used. For \eqref{high}, a vector
outside \(V_C\) in \eqref{attach} contains the nonroot part of
\(z_C\) from previously chosen, strictly higher blocks. That part
cannot cancel against \(V_C\).

For every \(\gamma\in J_*\), put
\[
 S_\gamma=\sum_{\lambda_C>\gamma} V_C .
\]
This is exactly the frozen space at step \(\gamma\). We have
\begin{align}
 S_\gamma&\subseteq\bigcup_{\lambda_C\ge\gamma} D_C,\label{cover}\\
 D_C&\subseteq S_\beta\quad
      \text{if }\beta\in J_*,\ \beta<\lambda_C .\label{nest}
\end{align}
Indeed, for \eqref{cover} every previously uncovered coset was assigned
a copy at step \(\gamma\). For \eqref{nest}, \(V_C\) occurs in the
sum defining \(S_\beta\), and any additional vector \(z_C\) came from
copies with cutoff strictly above \(\lambda_C\).

\partstep{Step 4. The proposed common extension}

All new tables have the same finite domain \(X\), the span of the union
of the selected generator sets. When we specify a map by \(a\pi\),
\(a\) denotes the corresponding table on the common space \(V\).
\begin{enumerate}[label=\textup{(\alph*)}]
\item For a base index in \(F_*\) use \(a\pi\) on all of \(X\).
For a nonroot base index of \(C\) use \(a\pi\) on \(D_C\) and extend
independently to \(X\).
\item At a common positive stage \(\gamma\in J_*\), for each index
\(n\) in its table use \(a\pi\) on \(S_\gamma\) and extend independently
to \(X\). Include all promises from copies with \(\lambda_C>\gamma\).
\item Every other retained positive stage belongs to a unique copy
\(C\). For each of its indices use \(a\pi\) on \(D_C\), extend
independently to \(X\), and include that copy's promises.
\end{enumerate}
Each map extends every original table that it must extend, because
\(\pi\) restricted to each \(V_C\) is the inverse of realization.
The union contains only finitely many stages and promises.

\step{The base condition}
A nonroot distinguished fiber from \(C\) is confined to \(D_C\)
by \eqref{ind}. It misses \(R\) by \eqref{ownership} in its original
copy and the placement of nonroot generators. Thus fibers from
nonroot indices of different copies are disjoint by \eqref{intersect}.
For two root indices, a root and a nonroot index, or two nonroot indices
in one copy, membership in both fibers would project under \(\pi\)
to membership in two distinct distinguished fibers of the common
table. All fibers consist of odd vectors by parity preservation.

For a root index, the bound in \eqref{ownership} holds on \(R\) by
the original condition and off \(R\) by the placement of the nonroot
blocks. For a nonroot index in \(C\), it holds on \(V_C\) by the original
condition, and on \(D_C\setminus V_C\) by \eqref{high}. Hence the base
table is a condition extending all the retained bases.

\step{Agreement of earlier coordinates}
For a copy \(C\), a vector \(y\in D_C\), and any coordinate \(a\)
retained from \(C\), the proposed table satisfies
\begin{equation}\label{agree}
             a(y)=a\big((\pi y)^C\big).
\end{equation}
At base rows and private positive stages this follows from the
definition on \(D_C\). At a common stage \(\beta<\lambda_C\) it follows
from \eqref{nest}. Here both arguments belong to the relevant domain
on which the table was defined by folding.

\partstep{Step 5. Verification in increasing stage order}

Let \(p_C\) be the original condition of copy \(C\), put
\(p_C^-=p_C\res\lambda_C\) (the whole condition at \(\infty\)),
and pad by empty tables. Denote the proposed union of extended
tables by \(u\). We prove simultaneously, in increasing order, that
\begin{equation}\label{sync}
 u\res\eta\in\PP_\eta,\qquad
 (\forall C)\quad u\res\eta\le p_C^-\res\eta
 \qquad(1\le\eta\le\theta).
\end{equation}
The base case was proved above. Suppose \eqref{sync} holds at
\(\eta=\delta\). Whenever \(\lambda_C\ge\delta\), we have
\(u\res\delta\le p_C\res\delta\), including at equality of the
cutoff and the stage.

Here is precisely how a witness is used. Suppose \(p_C\) had a promise
at \(\delta\) with an original collision at \(v\in V_C\) and list
\(L\) for the interval \(J\). If \(\lambda_C\ge\delta\) and
\(y\in D_C\) satisfies \(v=(\pi y)^C\), then
\begin{equation}\label{transfer}
 \begin{aligned}
 p_C\res\delta &\Vdash
   (\forall z\in G)\ \Bigl[\bigl((\forall a\in L)\ a(z)=a(v)\bigr)
                      \Longrightarrow\ \dot f_\delta(z)\in J\Bigr],\\
 u\res\delta &\Vdash (\forall a\in L)\ a(y)=a(v),\\
 u\res\delta &\Vdash \dot f_\delta(y)\in J .
 \end{aligned}
\end{equation}
The first line is preparation. Every listed coordinate lies strictly
below \(\delta\) and was retained. Its table in the combined prefix
already decides both values in the second line, equal by \eqref{agree}.
The last line follows by strengthening and substitution. No part of
\(u(\delta)\) has yet been assumed valid.

\step{An active stage outside \(J_*\)}
Let \(C\) be its unique retained copy. Given a retained promise
\((n,x,J)\) and a collision \(q_{\delta,n}(y)=q_{\delta,n}(x)\),
we have \(x\in V_C\), so \eqref{ind} gives \(y\in D_C\).
In the original table of \(C\), \((\pi y)^C\) collides with that same
promise. Apply \eqref{transfer} in that copy, obtaining the required
\(\dot f_\delta(y)\in J\) below the combined prefix.

\step{A common stage \(\gamma\in J_*\)}
For a retained promise \((n,x,J)\) the vector \(x\) belongs to
\(S_\gamma\). Any collision with it gives \(y\in S_\gamma\) by
\eqref{ind}. Choose \(C\) with \(y\in D_C\) and
\(\lambda_C\ge\gamma\) by \eqref{cover}. The promise may have
come from a different copy. Equality of the finite patterns ensures
that the original table of \(C\) at \(\gamma\) contained
\((n,(\pi x)^C,J)\). Its map takes the same value at \((\pi y)^C\)
and \((\pi x)^C\), since the combined map on \(S_\gamma\) is
\(a\pi\). This equality is tested in the original table of \(C\).
When \(\lambda_C=\gamma\), the combined map need not agree with
that table on \(V_C\). In particular \((\pi y)^C\) itself may be outside
\(S_\gamma\). Apply \eqref{transfer} with \(\delta=\gamma\)
and \(v=(\pi y)^C\). This proves \(u\res\gamma\Vdash
\dot f_\gamma(y)\in J\).

When \(C\) was introduced at step \(\gamma\), its own
stage-\(\gamma\) table was discarded. We used that table only to
identify the instance of \eqref{witness} already forced by its lower
restriction. The function name at this common ordinal is identical
for every copy. At a private stage all information came from just
one copy.

This verifies every promise on the whole finite domain. Hence
\eqref{pairs} gives \(u\res(\delta+1)\in\PP_{\delta+1}\).
For every \(C\) with \(\lambda_C>\delta\) and a table at \(\delta\),
the union keeps all its indices, extends all its values on \(V_C\),
and contains all its promises. All remaining truncated conditions
have the empty table there. This is precisely the extension clause
of \eqref{sync} at \(\delta+1\), also when no table is present.
At limits use finite support and the direct union definition.
Thus \(u\) extends both full copies \(A,B\). For the base alone
the same argument has \(J_*=\varnothing\).
\end{proof}

\begin{rem}[Finite families]
In fact every uncountable family has an uncountable subfamily whose
finite subsets have common extensions. Reserve the first \(\omega\)
copies after thinning. Start with any nonempty finite set of remaining
full copies, replacing the initial \(2\) in the size bound by its
cardinality. The reserved copies provide any needed finite number
of lower blocks in reverse order. The nonroot spaces of the initial
copies are in direct sum because they have disjoint basis blocks.
Their tables have the same finite pattern. Thus the construction of
\(X,\pi\) and the verification of \eqref{sync} apply unchanged. This is precaliber \(\aleph_1\).
\end{rem}

\begin{rem}[Failure of an amalgamation without auxiliary copies]\label{mixed}
At the first positive stage let \(f\) be zero on the parts \(U_i\)
indexed by nonzero limit ordinals and one elsewhere. This is continuous
by the partition. Form a sequence of \(\omega_1\) successive pairs
\(i_C<j_C\) of nonzero limit ordinals. In each pair use the same
two injective base rows in basis positions and the same injective
table for \(q_0\) with promise \((0,e_{i_C},(-1/2,1/2))\).
Each copy is prepared, with witness \(h_{i_C}\).
Reserve the first \(\omega\) pairs and take \(A,B\) from the tail.

Suppose one folds \(q_0\) across the two blocks and merely extends
each base row independently from its own block. The vector
\(y=e_{i_A}+e_{j_A}+e_{j_B}\) collides with \(e_{i_A}\) but is in no
distinguished fiber of that base table. The base can be strengthened
to put \(y\) into the part of a fresh successor ordinal strictly
between \(\max\supp y\) and \(b(y)\), by Lemma~\ref{base-dense}.
That strengthening forces \(f(y)=1\). So the proposed prefix does
not force validity. In the actual construction the copy attached to
\(y+R\) has \(h_{i_C}(y)=h_{i_C}(e_{i_C})\), forcing \(f(y)=0\)
before the common stage is verified.
\end{rem}

\section{Scheduling all functions and comparing the models}\label{models}

\subsection{Cardinal bounds and names}

In the ground model take \(\kappa=2^{\aleph_1}\). Then
\begin{equation}\label{card}
 \kappa^{\aleph_1}=\kappa,\qquad \cf(\kappa)>\aleph_1 .
\end{equation}
The first equality is cardinal arithmetic. The cofinality bound is
a case of \cite[Theorem~5.16(ii)]{Jech}. Indeed, if
\(\mathcal P(\omega_1)\) were a union of at most \(\aleph_1\) sets of
size \(<\kappa\), partition \(\omega_1\) into that many disjoint sets
of size \(\aleph_1\). On each piece choose a trace omitted by the
corresponding family. Their union belongs to none of the families.
We do not require \(\kappa\) regular.

Construct the iteration up to length \(\kappa\). At every initial segment
the theorem on the chain condition applies to the names chosen so far.
This justifies using the ground-model \(\omega_1\) throughout.
A ccc order preserves cardinals and cofinalities. Given a name for an
ordinal-valued function on a fixed ordinal, at each argument a maximal
antichain deciding the value gives only countably many possible values.
The union of these sets gives the usual range bound, excluding a new
surjection onto a larger uncountable cardinal or a new shorter cofinal
map into an ordinal of uncountable cofinality. Indeed, the union
for any fixed infinite domain \(\mu\) has size at most \(|\mu|\)
in the ground model. Cofinalities cannot increase, and countable
cofinality of a limit cannot drop to a finite one. See also
\cite[Theorem~14.34]{Jech}.

By \eqref{pairs} and finite support, each \(\PP_\alpha\),
\(\alpha\le\kappa\), itself has at most \(\kappa\) conditions.
We can thus take the entire order as our dense family. Encode a function \(G\to\R\) as a subset of
\(G\times\mathbb Q\) via its rational lower cuts. For each membership
test take a countable maximal antichain of conditions in the dense family
deciding the test, with a truth value on each member. There are at most
\[
  (\kappa^{\aleph_0})^{\aleph_1}=\kappa
\]
such systems of decisions. Every subset of \(G\times\mathbb Q\) in an extension
has one of these names. This is the nice-name argument applied to the
dense family. It also bounds \(2^{\aleph_1}\) in the final model by
\(\kappa\).

\subsection{The negative model}

At stage \(\alpha<\kappa\) enumerate those \(\PP_\alpha\)-names for
subsets of \(G\times\mathbb Q\) with indices \(\xi<\kappa\), allowing
repetitions. Fix an injection
\[
 s:\kappa\times\kappa\to\kappa,\qquad s(\alpha,\xi)>\alpha .
\]
It exists by well-ordering the pairs in type \(\kappa\) and at each
step using an unused ordinal above the required lower bound. At
\(\delta=s(\alpha,\xi)\) interpret the indicated earlier name.
If it gives a real function continuous for \(\tau_\delta\), use this
function. Otherwise use the zero function. This case distinction is
made in the intermediate extension, so the resulting name is forced
continuous even when the top condition does not decide which case holds.
Use zero at any remaining positive stage. There is no circularity since
the name list used at \(\delta\) was available at \(\alpha<\delta\).

\begin{prop}\label{negative}
In the extension by \(\PP_\kappa\), \(G\) with the initial topology from
all the constructed maps is a weird RF group, and
\(\frc=2^{\aleph_1}=\kappa\).
\end{prop}
\begin{proof}
Let \(f:G\to\R\) be continuous for the final topology. Its lower-cut
name as above uses at most \(\aleph_1\) conditions of finite support.
By \eqref{card} those supports are bounded in \(\kappa\).
All deciding antichains then lie in a single prefix order and remain
maximal there. Their evaluations depend only on the prefix generic.
Being a proper nonempty rational lower cut with no greatest element
is absolute between these models. Hence the code already gives a real
function in that prefix extension. This alone does not establish
continuity there.

We must also bound the coordinates witnessing continuity. For every
\(x\in G\) and every rational open interval \(J\ni f(x)\), choose a
finite list of coordinates \(L(x,J)\) such that
\begin{equation}\label{reflect}
 \{z\in G:(\forall a\in L(x,J))\ a(z)=a(x)\}\ \subseteq\ f^{-1}(J).
\end{equation}
These sets form a neighborhood base because the coordinate groups
are discrete. The union of the lists uses at most \(\aleph_1\)
coordinates. Their stages are bounded in \(\kappa\), since ccc preserves
\eqref{card}'s cofinality bound. Choose \(\alpha<\kappa\) large enough
to contain the name for \(f\) and all those coordinates.

For each individual \(x,J\), the finite list belongs to that model.
Assertion \eqref{reflect} involves just the fixed set of finite vectors,
the function, and maps already present, and is absolute. Consequently
\(f\) is continuous there. We do not need the entire family of choices
to belong to the intermediate model. Take a nice name for the cuts
in this prefix using its own dense family. Its index in the
\(\alpha\)-list gives a scheduled later stage. The function is still
continuous there by the same individual witnesses in \eqref{reflect}.
The scheduled case distinction thus selects the given function in
this generic extension, regardless of what other branches select.

Lemma~\ref{single} now gives a factor for \(f\). The interval condition
\eqref{global} remains true in the final extension because its quantifiers
range over the fixed vectors, integers and rational intervals. This
argument uses the actual subgroup \(q(G)\) with its subspace
topology in the final \(W^\omega\). Its countable cylinder base
still witnesses second countability and continuity of the decoder.
This proves RF in the final universe. The partition and the Hausdorff group
topology of Section~\ref{base} persist. The distinct parts \(U_i\)
are still \(\aleph_1\) in number. This proves failure of
pseudo-\(\aleph_1\)-compactness.

For the lower bound on the continuum, every positive stage \(\delta\)
adds a real \(r_\delta\) given by the zeroth bit of
\(q_{\delta,n}(e_0)\) at each \(n\). For any real from the preceding
model and any condition, include \(e_0\) in the table and add a fresh
\(n\) with no promise, assigning the opposite bit at \(e_0\). The
resulting dense requirement makes \(r_\delta\) new. Thus there are
\(\kappa\) distinct reals. Together with the upper bound on
\(2^{\aleph_1}\) this proves the equality.
\end{proof}

\begin{rem}[Character of the group]\label{character}
For each \(\delta>0\), \(q_{\delta,0}\) is discontinuous for the earlier
topology. Indeed, any earlier basic identity neighborhood is a subgroup
of countable index, hence uncountable. In the stage forcing one can
include index \(0\) and choose a vector in that neighborhood outside
the current finite-dimensional domain. Extending independently on its new directions
makes the value there nonzero. This is dense for each earlier basic
neighborhood. All finite lists of earlier indices in the final model
already belong to the earlier model. A final local base of size
\(<\cf(\kappa)\) could therefore be refined point by point to basic
neighborhoods with stages bounded below some \(\delta<\kappa\).
None could be contained in \(\ker q_{\delta,0}\). This contradiction
gives \(\chi(G)\ge\cf(\kappa)>\aleph_1\), in accord with \cite[Thm.~A]{RS}.
\end{rem}

\subsection{The positive model and relative consistency}

For the cardinal values in Theorem~\ref{main} there is a short
argument. Start with GCH. The Solovay--Tennenbaum theorem
\cite{ST}, in the form of \cite[Theorem~16.13]{Jech} with the regular
cardinal \(\aleph_2\), gives a ccc extension satisfying Martin's
axiom and \(\frc=\aleph_2\). Martin's axiom implies
\(2^\lambda=\frc\) for each infinite \(\lambda<\frc\)
\cite[\S3.1]{MS}, \cite[Theorem~16.20]{Jech}. Thus
\(2^{\aleph_1}=\frc\) there. Proposition~\ref{ma} applies since every
\(\sigma\)-linked poset is ccc.

\step{Matching the ground-model value of \(2^{\aleph_1}\)}
There is a useful refinement that works even if the original
\(\kappa=2^{\aleph_1}\) is singular. We give the argument to clarify
exactly how much of Martin's axiom the positive direction uses.
In a separate
finite-support iteration of length \(\kappa\) use the same scheduling
argument. Code a nonempty order on a subset of \(\omega_1\), a specified
countable cover by linked sets, and a sequence of \(\omega_1\) dense
sets by a subset of a fixed ground-model set of size \(\aleph_1\).
Any instance of the restricted axiom can be so coded after
relabeling the order and padding the list of dense sets.
At its scheduled stage force with the coded order if the entire code
is valid and use the trivial order otherwise. At unscheduled stages
select the trivial order. At every stage use the product of the selected order with
\(\operatorname{Fn}(\omega,2,{<}\omega)\), the countable Cohen order.
A valid selected order is ccc, since an antichain meets each linked
set at most once. Its product with a countable order is ccc by
thinning to a constant second component. The finite-support
iteration theorem \cite[Theorem~16.9]{Jech} applies. At each stage
choose a name for an enumeration of the selected product of length
\(\omega_1\), allowing repetitions. Strengthening prefixes to decide
the indices of the entries, starting with the largest active stage,
gives a dense set described by finite sequences of stages and indices.
At limits this holds by the direct union definition. Its size is at most
\(\kappa\), just as required for the name count in Section~\ref{models}.
One may adjoin a largest element to any
coded order when forming the iteration. The old order is dense
and the listed dense sets stay dense.

Every final code occurs at a bounded stage by the same count of
antichains. In fact each deciding condition belongs to a bounded
prefix by finite support, and at most \(\aleph_1\) such bounds are
needed. The entire deciding system may be evaluated there. Validity, including the given linked cover and the given
dense sets, is absolute once the code is present. The tests quantify
only over its fixed underlying ordinals. The projection of the generic filter at the
scheduled stage onto the coded order meets all the listed dense sets
and remains directed. If a largest element was added, discard it
after projection. This yields the required restricted axiom. The Cohen reals
and the name bound give \(\frc=2^{\aleph_1}=\kappa\). This is the
usual bookkeeping for Martin's axiom with an explicit linked cover
included in the code. No assertion about full Martin's axiom at
singular continuum is needed.

\begin{proof}[Proof of Theorem~\ref{main}]
G\"odel's constructibility theorem \cite{Godel}, in the ZFC
formulation of \cite[Ch.~13]{Jech}, allows us to start with GCH.
The preceding argument gives \textup{(i)}. For \textup{(ii)} use
Proposition~\ref{negative} with \(\kappa=\aleph_2\).
The character estimate in Remark~\ref{character} gives
\(\chi(G)\ge\aleph_2\). Since the defining family has at most
\(\aleph_2\) maps to countable discrete spaces, its finite cylinders
give \(w(G)\le\aleph_2\). The first countably many base maps separate
points by Lemma~\ref{base-dense}, and finite intersections of kernels
give the asserted local base. In particular, this example cannot be
a \(P\)-group. The intersection of the first countably many base
kernels is trivial, and a discrete group of this size cannot be RF.

Both arguments use set forcing. For the relative consistency
conclusion one may translate any proposed finite proof of a
contradiction in the extension theory by the forcing relation.
Only finitely many instances of ZFC occur in that proof. This would
yield a proof in the ground theory that the largest condition forces a
contradiction \cite[pp.~218--219]{Jech}. No hypothesis on the existence
of a countable transitive model of all of ZFC is required.
\end{proof}

\section{Consequences for images and products}\label{applications}

\begin{cor}\label{equiv}
Over ZFC each of the following assertions is equivalent to \(\propQ\).
\begin{enumerate}[label=\textup{(\roman*)}]
\item Every \(\R\)-factorizable group is \(m\)-factorizable.
\item For every \(\R\)-factorizable group \(G\), the group
\(G\times K\) is \(\R\)-factorizable for every compact group \(K\).
\item For every \(\R\)-factorizable group \(G\), the group
\(G\times(\mathbb Z/2\mathbb Z)^{\omega_1}\) is \(\R\)-factorizable.
\end{enumerate}
Hence each assertion is independent even with
\(2^{\aleph_0}=2^{\aleph_1}=\aleph_2\), relative to the consistency of ZFC.
\end{cor}
\begin{proof}
The first equivalence is the metric factorization criterion of
Section~\ref{prelim}. The compact product criterion there gives
\textup{(i)} \(\Rightarrow\) \textup{(ii)} and
\textup{(iii)} \(\Rightarrow\) \textup{(i)}. The remaining implication
is immediate.
\end{proof}

\pagebreak[3]
\begin{cor}\label{pimage}
Assume that ZFC is consistent. Under the same cardinal arithmetic,
it is independent whether every \(P\)-group that is a continuous image of
an RF group is RF \cite[Problem~4.5]{TkImages}. The map need not be a homomorphism.
\end{cor}
\begin{proof}
Pulling back a locally finite family shows that continuous images
preserve pseudo-\(\aleph_1\)-compactness. Thus \(\propQ\) and the
\(P\)-group criterion in Section~\ref{prelim} give the positive answer.
In the negative model label the clopen parts bijectively by the
elements of a discrete Boolean group of size \(\aleph_1\).
The resulting continuous surjection has a \(P\)-group as its range.
This group is not \(\omega\)-narrow, so it cannot be RF.
\end{proof}

We give an explicit countable factor for the obstruction in
\cite[Theorem~A]{RS} and the reduction following Problem~6.8 in \cite{LRS}.

\begin{prop}\label{products}
If \(G\) is \(\R\)-factorizable and fails to be \(\pc\), then
\(G^2\) fails to be \(\R\)-factorizable. Moreover, there is a countable
precompact Boolean group \(H\) of weight \(\aleph_1\) such that
\(G\times H\) fails to be \(\R\)-factorizable, whereas \(G\times H_d\)
is \(\R\)-factorizable for the discrete version \(H_d\) of \(H\).
\end{prop}
\begin{proof}
Use the disjoint locally finite open sets, points \(d_i\), and functions
\(u_i\) in the proof of Lemma~\ref{matrix}. On \(G^2\) the continuous
function \(\sum_i u_i(x)u_i(y)\) has value \(1\) at \((d_i,d_i)\)
and \(0\) at \((d_i,d_j)\) for \(i\ne j\). If it factored through a
homomorphism \(q\) to a second-countable group with continuous
decoder \(h\), the set of pairs \((s,t)\) with \(h(st)>1/2\) would
be a countable union of rectangles. Pulling back via
\(i\mapsto q(d_i,e)\) and \(j\mapsto q(e,d_j)\) would express the
uncountable diagonal as a countable union of rectangles contained
in it, which is impossible.

For the other assertion start with \(H=\bigoplus_\omega\F\).
Its algebraic dual is isomorphic to \(\F^\omega\), of dimension
\(\frc\) over \(\F\), since a vector space of infinite dimension
over a finite field has cardinality equal to its dimension.
Extend the coordinate functionals to a linearly independent family
\((\ell_i)_{i<\omega_1}\) and give \(H\) the topology induced by
the diagonal into \(\F^{\omega_1}\). The coordinates separate points.
Each finite projection is onto by linear independence, so this is a
dense subgroup of a compact group and is precompact. A countable
local base would yield a countable set \(A\) of indices such that every
\(\ker\ell_i\) contains the intersection of the kernels from a finite
subset of \(A\). For \(i\notin A\) this would put \(\ell_i\) in
the span of that finite set, a contradiction. Hence \(w(H)=\aleph_1\).

View the values \(0,1\) of the functionals as reals. Local finiteness
gives a continuous function
\[
 F(x,y)=\sum_{i<\omega_1}u_i(x)\ell_i(y),\qquad (x,y)\in G\times H.
\]
If \(F=hq\) were a factorization, then
\(\ell_i(y)=h(q(d_i,0)q(e,y))\) for each \(i\).
The map \(y\mapsto q(e,y)\) would be a topological embedding, since
it is continuous and all the separating functionals generating the
topology factor continuously through it. This contradicts the weight
of \(H\). Finally, for an arbitrary continuous real function on
\(G\times H_d\), factor its countably many \(G\)-slices and take
their diagonal together with the identity on \(H_d\). The decoder is
continuous on each open slice, proving the last assertion.
\end{proof}

In the negative model \(G\times H_d\to G\times H\) is a continuous
bijective homomorphism onto a non-RF group. It cannot be open
\cite[Theorem~3.10]{TkSub}. This gives consistent negative answers to
\cite[Questions~2 and~3]{RS} on images and squares and to
\cite[Problem~6.8]{LRS} on countable factors. The positive model
does not by itself settle these three questions.

\end{document}